\documentclass[a4paper,12pt]{article}
\usepackage[T1]{fontenc}
\usepackage{lmodern}
\usepackage{xcolor}
\usepackage[textwidth=165mm,textheight=235mm]{geometry}
\usepackage{amsmath,amssymb,amsthm,mathtools}
\usepackage{graphicx,booktabs,microtype}
\usepackage{aliascnt}
\usepackage[hidelinks]{hyperref}
\hypersetup{pdftitle={Exact positivity certificates for polynomials over D-finite functions},
  pdfauthor={Didier Henrion, Alaa Ibrahim, Victor Magron}}
\usepackage[capitalise,noabbrev]{cleveref}

\newtheorem{theorem}{Theorem}
\newcommand{\sharedthm}[2]{%
  \newaliascnt{#1}{theorem}\newtheorem{#1}[#1]{#2}\aliascntresetthe{#1}}
\sharedthm{lemma}{Lemma}
\sharedthm{proposition}{Proposition}
\sharedthm{corollary}{Corollary}
\theoremstyle{definition}
\sharedthm{definition}{Definition}
\sharedthm{algorithm}{Algorithm}
\sharedthm{example}{Example}
\newtheorem{problem}{Problem}
\theoremstyle{remark}
\sharedthm{remark}{Remark}
\crefname{problem}{Problem}{Problems}
\crefname{algorithm}{Algorithm}{Algorithms}
\crefname{remark}{Remark}{Remarks}
\crefname{figure}{Figure}{Figures}
\DeclareMathOperator{\primal}{P}
\DeclareMathOperator{\dual}{D}
\newcommand{\R}{\mathbb{R}}
\newcommand{\Q}{\mathbb{Q}}

\title{\textbf{Exact positivity certificates for polynomials over D-finite functions}}
\author{Didier Henrion$^{1,2}$, Alaa Ibrahim$^1$, Victor Magron$^1$}
\date{\today}

\begin{document}
\maketitle
\footnotetext[1]{CNRS, LAAS, Universit\'e de Toulouse, 7 avenue du colonel Roche,
F-31400 Toulouse, France.}
\footnotetext[2]{Faculty of Electrical Engineering, Czech Technical University in Prague,
Technick\'a 2, CZ-16626 Prague, Czechia.}

\begin{abstract}
Computer algebra offers well-developed algorithms to prove identities between D-finite
functions, which are solutions of linear differential equations with polynomial coefficients.
However, proving inequalities, or equivalently, the positivity of a D-finite function, remains
an open problem in general. We certify the positivity of a polynomial $p$ with rational
coefficients along the trajectory $(t,x(t))$ of a D-finite function $x$, over a bounded time
interval. The certificate is a polynomial with rational coefficients that remains below $p$, is
nondecreasing along the trajectory and is positive at the initial time. The first two
properties are proved by exact sums-of-squares (SOS) identities, computed directly from the
differential equation of $x$, without computing that of $p(t,x(t))$ and without approximating
$x$. Our main result is that such a certificate exists and can be computed whenever $p$ is
positive along the trajectory, an analogue of Putinar's Positivstellensatz. To compute it, we
adapt the moment-SOS hierarchy to the dynamics and turn the numerical solution of the resulting
semidefinite programs into an exact certificate. The method is implemented in the Julia package
\texttt{DynamicalPositivity}.
\end{abstract}

\section{Introduction}\label{sec:intro}

We consider D-finite functions, that is, solutions of linear differential equations with
polynomial coefficients,
\begin{equation}\label{eq:intro-ode}
a_k(t)\,x^{(k)}(t)+\dots+a_1(t)\,\dot x(t)+a_0(t)\,x(t)=0,
\end{equation}
where $a_0,\dots,a_k\in\mathbb{R}[t]$ are polynomial coefficients (with $a_k$ not identically zero) and $x^{(k)}(t):=d^k x(t)/dt^k$ denotes the $k$-th derivative of $x(t)$ as a function of $t \in \R$.  On an interval $I$ where $a_k$ does not
vanish, every solution of~\eqref{eq:intro-ode} is analytic on $I$ and is uniquely determined by
its initial values $x(t_0),\dots,x^{(k-1)}(t_0)$ at any point $t_0\in I$. D-finite functions are
closed under sum, product and differentiation, and these operations are
effective~\cite{stanley1980,salvy2019linear}. Identities between them can thus be proved
automatically, whereas proving inequalities, or equivalently the positivity of a D-finite
function, remains an open problem in general. 
The situation is well understood in the static case, where the goal is to minimize a given polynomial on a feasible set $K$ defined by finitely many polynomial inequality constraints, i.e., on a basic compact semialgebraic set. 
If $K$ satisfies an assumption slightly stronger than compactness, the positivity of a polynomial over $K$ can be certified by sums-of-squares (SOS) identities, checked in exact arithmetic and computed by
the moment--SOS hierarchy~\cite{lasserre2001,henrion2020moment}. 
We ask whether such SOS identities exist and can be computed for the positivity of a polynomial evaluated along a D-finite function on a finite time horizon. More precisely, we consider the following problem.

\begin{problem}\label{pb:main1}
Given rational numbers $t_0<t_1$, polynomials $a_0,\dots,a_k\in\mathbb{Q}[t]$ such that $a_k$
does not vanish on $[t_0,t_1]$, rational initial values $x(t_0),\dots,x^{(k-1)}(t_0)$, and a
polynomial $p\in\mathbb{Q}[t,x_1,\dots,x_k]$, decide whether
\[
p\big(t,x(t),\dot x(t),\dots,x^{(k-1)}(t)\big)>0\qquad\text{for all }t\in[t_0,t_1],
\]
where $x$ is the solution of~\eqref{eq:intro-ode} with these initial values, and, if so, give a
certificate of it. 
\end{problem}

For effectivity and simplicity, we state our algorithms and results over the rationals.
Write $I=[t_0,t_1]$ and $h(t):=p(t,x(t),\dots,x^{(k-1)}(t))$.
We give a semidecision procedure for positivity. It terminates with a certificate whenever $h>0$ on $I$.

\subsection{An illustrative example}\label{sec:intro-example}

Take $p=2tx_1-x_1^2+\frac15$. This
polynomial is not positive on the box $K=[0,1]^2$ as  its minimum on $K$ is $p(0,1)=-\frac45$.

\begin{figure}[ht]
\centering
\includegraphics[width=0.56\textwidth]{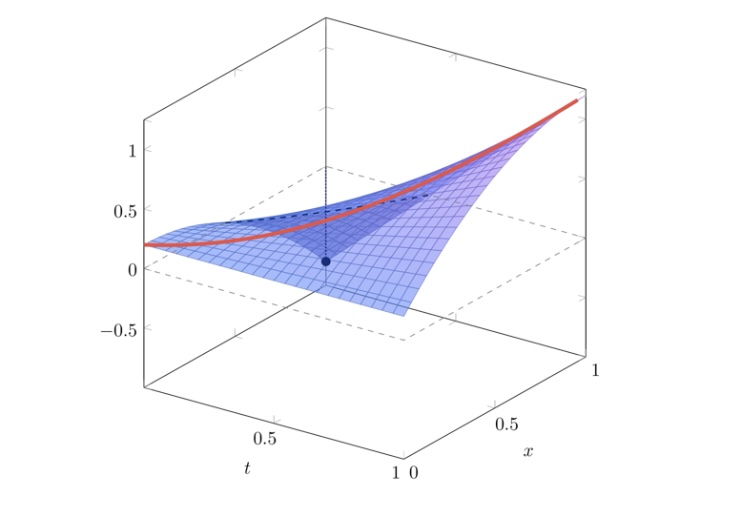}
\caption{The graph of $p$ on $K=[0,1]^2$ (blue) and the values of $p$ at the points
$(t,x(t))$, $t\in[0,1]$ (red). The dot is the minimum $p(0,1)=-\frac45$ of $p$ on $K$.}
\label{fig:intro}
\end{figure}

Now, take $x(t)=\frac59(e^t-1)$, which is the solution of $\ddot x=\dot x$ with $x(0)=0$ and
$\dot x(0)=\frac59$. 
As $x$ is increasing and convex, $x(0)=0$ and $x(1)<1$,
we have $0\le x(t)\le t$ on $[0,1]$. Thus $h(t)=p(t,x(t))=\frac15+x(t)(2t-x(t))$
satisfies $\min_{t\in[0,1]}h(t)=h(0)=\frac15>0$, see
\cref{fig:intro}.

In the static polynomial setting, the lower bound $-\frac{4}{5}$ on $p$ over
$K=\{(t,x_1)\mid t(1-t)\ge0,\ x_1(1-x_1)\ge0\}$ is proved by the SOS representation
\[
p+\tfrac45=(t+x_1-1)^2+t^2+2\,t(1-t)+2\,x_1(1-x_1).
\]
Each term on the right-hand side is nonnegative on $K$. This identity is a
\textit{certificate} of the bound, since it can be checked by expansion in
exact arithmetic, independently of how it was computed. For \cref{pb:main1}
we seek a similar certificate that takes the differential equation into account.

\subsection{Contribution}\label{sec:contribution}

\begin{figure}[ht]
\centering
\includegraphics[width=0.6\textwidth]{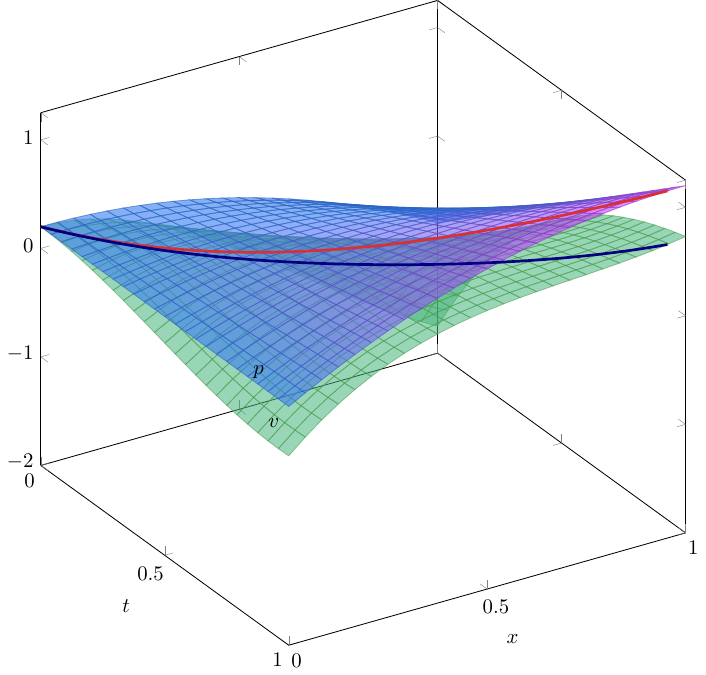}
\caption{Along the trajectory, the cubic $v(t,x(t))$ (blue) is nondecreasing
and stays below $h(t)$ (red), certifying $h\ge\frac{199}{1000}$ on $[0,1]$.}
\label{fig:cert}
\end{figure}

In this work, we compute \emph{exact certificates} of $h>0$ on $[t_0,t_1]$, that is,
certificates given by rational data and checked in exact arithmetic (\cref{def:exact}). They are computed directly from the
differential equation of $x$, without approximating $x$ by polynomials. The
equation~\eqref{eq:intro-ode} becomes $\dot X=A(t)X$, where
$X(t):=\big(x(t),\dot x(t),\dots,x^{(k-1)}(t)\big)$ and $A$ is the companion matrix. The
certificate is a polynomial
$v\in\mathbb{Q}[t,x_1,\dots,x_k]$ such that, on a box $K$ containing the trajectory
$\{(t,X(t))\mid t\in[t_0,t_1]\}$,
\begin{equation}\label{eq:intro-tests}
p-v\ge0\qquad\text{and}\qquad
\mathcal{L}_Av:=\frac{\partial v}{\partial t}+\nabla_Xv\cdot A(t)\,X\ge0,
\end{equation}
both certified by SOS identities given by rational Gram matrices
(defined in \cref{sec:Prelim}), and $v(t_0,X(t_0))>0$. Along
the trajectory, $v$ is then nondecreasing and below $h$, so
$h(t)\ge v(t,X(t))\ge v(t_0,X(t_0))>0$ (\cref{fig:cert}).

\begin{samepage}
For the example, the certificate
\[
\begin{aligned}
v={}&\tfrac{199}{1000}+\tfrac{3}{500}t+\tfrac{1}{500}x_1-\tfrac{379}{250}t^2+\tfrac{707}{125}tx_1\\
&-\tfrac{98}{25}x_1^2+\tfrac{132}{125}t^3-\tfrac{297}{125}t^2x_1-\tfrac{43}{125}tx_1^2+\tfrac{246}{125}x_1^3
\end{aligned}
\]
proves $h\ge\frac{199}{1000}$ on $[0,1]$, close to the minimum $\frac15$. Its SOS identities are
given in Appendix~\ref{app:cert}.\par
\end{samepage}

Our main result is that such a
certificate exists and can be computed whenever $h>0$ on $[t_0,t_1]$ (\cref{thm:exact}), an
analogue of Putinar's Positivstellensatz \cite{putinar1993}. We compute $v$ with the moment-SOS hierarchy applied for
dynamical systems, and turn its numerical output into an exact
certificate (\cref{sec:exact}, see also~\cite{HIM26}). Here the rounding
procedure of~\cite{10.1016/j.tcs.2008.09.025} must preserve two SOS
identities sharing the same $v$. The method is implemented in the
Julia package \texttt{DynamicalPositivity}, with an independent exact checker
(\cref{sec:implementation}). The method assumes that the equation has no singular point on $[t_0,t_1]$ and
extends to polynomial differential equations, given a box containing the trajectory
(\cref{par:ext}).

\subsection{Related work}
\label{sec:prior}
\paragraph{Positivity tests for D-finite functions.}
Taking $p=x_1$ in \cref{pb:main1} asks whether $x$ itself is positive.
The set of D-finite functions is closed under addition, multiplication and differentiation~\cite{stanley1980,salvy2019linear}.
This observation brings inequalities for many special functions into
the same setting. Examples include bounds on ratios of hypergeometric
functions after determining the sign of the denominator~\cite{richards2019}
and Tur\'an-type inequalities for Struve functions~\cite{BPS17}.

There is a computational cost to passing from the equation for $x$ to
one for $h = p(t,x(t))$. If $p$ has degree $D$ in $X$, the monomials in the state
of degree at most $D$ span a space over $\Q(t)$ that is closed under
differentiation. Its dimension can be as large as $\binom{k+D}{D}$.
Elimination can also increase coefficient degrees~\cite{Kauers14} and
introduce apparent singularities. For instance, the entire function
$h(t)=e^t+t$ satisfies $(t-1)h''-th'+h=0$. The two inequalities
in~\eqref{eq:intro-tests} use the original system throughout.

One classical approach to positivity uses the linear recurrence satisfied by the Taylor coefficients of a D-finite function~\cite{GK05,KP10,IS24}. 
On $[0,1]$, a convergent expansion at zero with a positive constant term and nonnegative remaining
coefficients suffices. 
This condition is not necessary: in the example of \cref{sec:intro-example}, $h \ge 1/5 > 0$ on $[0,1]$, yet all Taylor coefficients
of $h$ from $t^5$ on are negative, starting with $-5/162$. 
Positivity certificates for recurrences are
available in several cases~\cite{IS25,Ibr25}. For integer recurrences
with constant coefficients, nonnegativity is decidable through order
five~\cite{OW14}. With polynomial coefficients, difficult cases arise
already at order two~\cite{Kenison21}.

Rigorous numerical methods can instead enclose $h$ on the whole
interval by controlling series truncation errors or using polynomial
approximations~\cite{mezzarobba2016,mezzarobba2019,BJM17,BBJ18}.
For transcendental functions, \cite{CHJL11} certifies an upper bound on the maximum approximation
error by combining an intermediate polynomial approximation of known
accuracy with an SOS test for nonnegativity.

The sign of the minimum explains when refinement can settle the
question. If $\min_I h>0$, a sufficiently accurate uniform enclosure
proves positivity. If $\min_I h<0$, a rigorous evaluation at a single
rational point where $h<0$ suffices to disprove it. When $\min_I h=0$,
refining enclosures alone may never settle the question. Taking $p=x_1^2$
shows that a general decision procedure would also decide whether $x$
has a zero in $I$. Even for constant coefficients this leads to the
bounded continuous Skolem problem, for which a decision procedure is
known under Schanuel's conjecture~\cite{COW16}.

\paragraph{Occupation measures and peak estimation.}
The minimum of $h$ can also be viewed as the least terminal cost of a
system whose initial state is fixed and whose stopping time is free.
Equivalently, one seeks the peak of $-p$ along the trajectory. This
viewpoint connects \cref{pb:main1} to the use of occupation measures
in optimal control.

An occupation measure records the time spent by a trajectory in each
region of time and state space. Integrating the chain rule relates
this measure to the initial and terminal states through linear
equations. 
These equations are used in~\cite{LHPT08}  to compute semidefinite bounds for optimal control
problems with polynomial data. Allowing the initial state to vary
also gives information about sets of trajectories.
Outer approximations of the
region of attraction of a target set over a finite horizon are obtained in~\cite{HK14}.
The same approach gives outer approximations of the maximum controlled
invariant set~\cite{KHJ14}.
For discrete time, certified outer approximations of
reachable sets for polynomial systems are obtained in~\cite{MGHT19}.
The monograph~\cite{henrion2020moment} develops the moment--SOS hierarchy
underlying these applications.

Peak estimation~\cite{miller2021recovery} can also be tackled by
optimizing over an occupation measure and a measure on the possible
stopping points. The dual formulation uses auxiliary functions of the
kind studied in~\cite{fantuzzi2020bounding}.
With our choice of signs, the dual constraints are precisely
of the form~\eqref{eq:intro-tests}. A positive lower bound can, for example,
certify that a system stays outside an unsafe region defined by
$p\le0$, a question also studied using barrier certificates~\cite{PJ04}.

\paragraph{From numerical bounds to rational certificates.}
A numerical solution can suggest a polynomial $v$ with positive initial
value while leaving small residuals in both SOS identities. If the
minimum is small, those residuals may be large enough to invalidate
the bound. The central issue is how to remove them while keeping the
initial value positive.

For a fixed polynomial, the procedure from~\cite{10.1016/j.tcs.2008.09.025}
rounds a Gram matrix and projects it onto the affine space defined by
coefficient matching. A sufficiently large positive definiteness margin
keeps the projected matrix positive semidefinite. The extension~\cite{KLYZ12} recovers exact identities involving both an SOS
numerator and an SOS denominator.
Suitable quadratic approximations can be combined with SOS certificates to bound nonlinear functions~\cite{Magron13,MAGW15}.
On a box, estimating a polynomial residual term by term gives a
rigorous correction to a numerical lower bound.
Alternatively, one can perturb the polynomial before optimization
and use this perturbation to absorb coefficient errors into an exact
rational decomposition~\cite{MS18,MS21}.

In our framework, the two SOS identities share $v$. Correcting $v$ in one of them
also changes the other. We use a diagonal shift of the projected Gram
matrices, as in prior work~\cite{naceur2025certified} on noncommutative optimization, and
compensate it by subtracting from $v$ a multiple of an affine function of time.
Both SOS identities then hold exactly over the rationals, and we quantify the
resulting loss in the lower bound.
Our general framework~\cite{HIM26} uses strict partitions of unity and recession directions in quadratic modules to correct coupled
SOS constraints.

\par\goodbreak
\begin{samepage}
\paragraph{Outline.}
\Cref{sec:Prelim} recalls the static case, i.e., how to minimize a polynomial on a basic compact
semialgebraic set.
\Cref{sec:problem} states the trajectory problem in vector form and
reduces it to the unit box. \Cref{sec:linear} expresses the minimum
along the trajectory as the common value of two infinite-dimensional linear programs over
measures and functions. 
\Cref{sec:relax} derives the corresponding 
moment--SOS hierarchy of finite-dimensional relaxations, proves convergence and attainment properties. 
\Cref{sec:exact} provides a symbolic procedure to turn numerical solutions into exact certificates. 
\Cref{sec:implementation}
presents the implementation and numerical experiments, and
\cref{sec:conclusion} discusses further directions.
Appendix~\ref{app:cert} gives the SOS identities of the example.\par
\end{samepage}

\section{Background on polynomial optimization}\label{sec:Prelim}


Let $X=(x_1,\dots,x_k)$ and let
\[
 K=\{(t,X)\in\mathbb{R}^{k+1}\mid g_i(t,X)\ge0,\ i=1,\ldots,m\}
\]
be non-empty and compact, with $g_i\in\mathbb{Q}[t,X]$ non-zero.
Write $g=(g_1,\dots,g_m)$. 
We recall the infinite-dimensional reformulation of static polynomial optimization, i.e., how to minimize   $p\in\mathbb{Q}[t,X]$ over all of $K$,
without imposing any differential equation.

We denote by $\mathcal M_+(K)$ the set of finite nonnegative Borel
measures on $K$. A measure $\mu\in\mathcal M_+(K)$ has mass
$\mu(K)=\int_K 1\,d\mu$. The measures of mass one form the set
$\mathcal P(K)$ of probability measures. For $z\in K$, the Dirac
measure $\delta_z$ assigns mass one to $z$, so that
$\int_K f\,d\delta_z=f(z)$ for every continuous function $f$ on $K$.

The polynomial $p$ is positive on $K$ if and only if its minimum
$p_K^\star$ is positive. We have
\begin{equation}\label{eq:static}
 p_K^\star=\min_{(t,X)\in K}p(t,X)
 =\min_{\mu\in\mathcal P(K)}\int_K p\,d\mu
 =\max\{\lambda\in\mathbb{R}\mid p-\lambda\ge0\text{ on }K\}.
\end{equation}
Indeed, every average of $p$ is at least $p_K^\star$, and the Dirac
measure at a minimizer attains this bound. The largest constant lower
bound is $p_K^\star$ itself. 

A symmetric real matrix $G$ is called \emph{positive semidefinite} (resp.~positive definite) if its minimal eigenvalue is nonnegative (resp.~positive). 
In this case we use the notation $G \succeq 0$ (resp.~$G \succ 0$). 

\subsection{Relaxation by pseudo-moments}

For $\alpha=(\alpha_0,\dots,\alpha_k)\in\mathbb N^{k+1}$, with
$\mathbb N=\{0,1,\dots\}$, put $|\alpha|=\sum_{j=0}^k\alpha_j$ and
\[
 w_\alpha:=t^{\alpha_0}x_1^{\alpha_1}\cdots x_k^{\alpha_k},\qquad
 y^\mu_\alpha:=\int_K w_\alpha\,d\mu .
\]
The numbers $y^\mu_\alpha$ are the \emph{moments} of $\mu$.
For any real array $y=(y_\alpha)_{|\alpha|\le 2r}$, the
\emph{Riesz functional} is defined as
\[
 L_y
 : f \left(= \sum_{|\alpha|\le 2r}f_\alpha w_\alpha\right) \mapsto \sum_{|\alpha|\le 2r} f_\alpha y_\alpha .
\]
In particular, $L_{y^\mu}(f)=\int_K f\,d\mu$ for $\deg f\le 2r$.

Let $b_j$ be the column vector of monomials of degree at most $j$ and
put $d_i:=\lceil\deg g_i/2\rceil$. For $r\ge\max_i d_i$, applying
$L_y$ entrywise gives the \emph{moment matrix} and the
\emph{localizing matrices}
\[
 M_r(y):=L_y(b_rb_r^\top),\qquad
 M_{r-d_i}(g_i\,y):=L_y(g_i\,b_{r-d_i}b_{r-d_i}^\top).
\]
For $y=y^\mu$ and $\mu\in\mathcal M_+(K)$ these matrices are positive
semidefinite. Indeed, their quadratic forms integrate $f^2$ and $g_i f^2$,
respectively, for polynomials $f$ of the corresponding degrees.

At a fixed order $r$, these conditions need not suffice for $y$ to be
the moments of a measure on $K$. We call arrays satisfying them
\emph{pseudo-moments}. For $2r\ge\deg p$, replacing moments by
pseudo-moments in~\eqref{eq:static} gives the relaxation
\begin{equation}\label{eq:static-mom}
 \primal_{K,r}:=\inf_y\big\{ L_y(p)\mid y_0=1,\ M_r(y)\succeq0,\
 M_{r-d_i}(g_i\,y)\succeq0,\ i=1,\dots,m\big\}.
\end{equation}
Here $y_0=1$ expresses the unit mass constraint. Every probability
measure on $K$ gives a feasible array with the same objective value,
so $\primal_{K,r}\le p_K^\star$.

\subsection{Strengthening by sums of squares}

On the dual side, we strengthen $p-\lambda\ge0$ on $K$ by requiring
an identity $p-\lambda=s_0+\sum_i s_i\,g_i$, where the $s_i$ are
sums of squares (SOS) of real polynomials. This identity proves
$p\ge\lambda$ on $K$, as the one in \cref{sec:intro} proves
$p\ge-\frac45$ on $[0,1]^2$. At order $r$, the
\emph{truncated quadratic module} is
\[
 \mathcal{Q}(g)_r:=\Big\{s_0+\sum_{i=1}^m s_i\,g_i\ \Big|\
 s_0,\ldots,s_m\text{ SOS},\ \deg s_0\le 2r,\ \deg(s_i g_i)\le 2r\ \forall i\Big\}.
\]
The resulting bound is
\begin{equation}\label{eq:static-sos}
 \dual_{K,r}:=\sup\{\lambda\in\mathbb R\mid p-\lambda\in \mathcal{Q}(g)_r\}.
\end{equation}

Every polynomial $s$ of degree at most $2j$ can be written
$s=b_j^\top G\,b_j$, and $G$ a symmetric matrix, called a
\emph{Gram matrix} of $s$. 
The polynomial $s$ is SOS if and only if it has a positive semidefinite Gram
matrix. 
When $G$ is rational and positive semidefinite, an $LDL^\top$ factorization over $\mathbb{Q}$ gives
$s=\sum_i c_i(\ell_i^\top b)^2$ with rational $c_i\ge 0$, so a certificate can be given by its
Gram matrices, which are more compact, or as a sum of squares.

Since an SOS has even degree unless it is zero, the degree bound
on $s_i g_i$ gives $\deg s_i\le 2(r-d_i)$. Writing
$s_i=b_{r-d_i}^\top G_i b_{r-d_i}$, we have
\[
 L_y(s_i g_i)=\operatorname{tr}\big(G_i M_{r-d_i}(g_i\,y)\big),
\]
and similarly $L_y(s_0)=\operatorname{tr}(G_0 M_r(y))$.
Thus the Gram matrices in~\eqref{eq:static-sos} correspond to the
matrix constraints in~\eqref{eq:static-mom}. Matching coefficients
in $p-\lambda=s_0+\sum_i s_i g_i$ gives linear equations, whose dual
variables are the $y_\alpha$. The coefficient of $\lambda$ gives
$y_0=1$. The two problems are therefore dual semidefinite programs
(SDPs). In particular, for any feasible $y$ and $\lambda$,
$L_y(p)-\lambda=L_y(p-\lambda)\ge0$. Hence
\[
 \dual_{K,r}\le\primal_{K,r}\le p_K^\star .
\]

Both bounds are nondecreasing with $r$. Indeed, an SOS identity
remains valid at the next order, and truncating pseudo-moments gives
feasible pseudo-moments at the preceding order. The following theorem
gives a sufficient condition for convergence of this moment--SOS
hierarchy~\cite{lasserre2001}.

\begin{theorem}[{Putinar~\cite{putinar1993}}]\label{thm:putinar}
Assume that $R^2-t^2-\|X\|^2=\sigma_0+\sum_i\sigma_i\,g_i$ for some $R>0$ and SOS $\sigma_i$.
Then every real polynomial $p$ positive on $K$ can be written
\[
p=s_0+\sum_is_i\,g_i\qquad\text{with } s_i \text{ SOS}.
\]
\end{theorem}

The assumption of \cref{thm:putinar} holds when the $g_i$ include the box constraints $1-t^2$ and $1-x_j^2$ defined
in \cref{sec:problem}, since $k+1-t^2-\|X\|^2=(1-t^2)+\sum_j(1-x_j^2)$.

Under this assumption, every $\lambda<p_K^\star$
satisfies $p-\lambda\in \mathcal{Q}(g)_r$ for some $r$, by \cref{thm:putinar}.
Both bounds therefore converge to $p_K^\star$.

SDP solvers return numerical solutions, for which the identity holds
only approximately. When the Gram matrices are in the interior of the positive semidefinite cone, the framework from~\cite{10.1016/j.tcs.2008.09.025} allows one to  obtain exact rational certificates by rounding and projecting the matrices onto the coefficient equations.

Along a D-finite trajectory the constant $\lambda$ becomes a function
$v$ that is nondecreasing along the flow (\cref{sec:linear}).
We then need two SOS identities sharing $v$ (\cref{sec:relax}),
and the rounding must preserve both (\cref{sec:exact}).

\section{Problem statement and setup}\label{sec:problem}\label{sec:reduction}

We restate \cref{pb:main1} in vector form. With
$X(t):=\big(x(t),\dot x(t),\dots,x^{(k-1)}(t)\big)$, the D-finite equation~\eqref{eq:intro-ode}
can be written as the first-order linear system
\begin{equation}\label{eq:Vectorform}
\dot X(t)=A(t)\,X(t),
\end{equation}
where $A(t)$ is the companion matrix
\[
A(t)=\begin{pmatrix}
0 & 1 & & \\
 & \ddots & \ddots & \\
 & & 0 & 1\\
-\frac{a_0(t)}{a_k(t)} & -\frac{a_1(t)}{a_k(t)} & \cdots & -\frac{a_{k-1}(t)}{a_k(t)}
\end{pmatrix}.
\]
Since $a_k$ has no zero on $[t_0,t_1]$, we denote by $X(t\mid X_0)$ the unique solution
of~\eqref{eq:Vectorform} with $X(t_0)=X_0$, where $X_0\in\mathbb{Q}^k$ is the vector of initial
values. Write $A=B/q$, where $B\in\mathbb Q[t]^{k\times k}$ and
$q\in\mathbb Q[t]$ satisfies $q\ge1$ on $[t_0,t_1]$. If $A$ is polynomial,
take $q=1$. Otherwise, $a_k$ has constant sign $\sigma$ on the interval.
Choose a rational $0<\delta<\min_{[t_0,t_1]}|a_k|$ and set
$q=\sigma a_k/\delta$ and $B=qA$. Such a $\delta$ can be found by using univariate real root isolation.

\begin{problem}[Vector form of \cref{pb:main1}]\label{pb:main}
Given $A=B/q$ as above, $X_0\in\mathbb{Q}^k$, rational numbers $t_0<t_1$ and
$p\in\mathbb{Q}[t,X]$, decide whether $p$ is positive\footnote{We require strict positivity.
Deciding whether $p$ vanishes somewhere on $C$ is at least as hard as the bounded continuous
Skolem problem (\cref{sec:intro}).} on the trajectory
\[
C:=\big\{\big(t,X(t\mid X_0)\big)\ \big|\ t\in[t_0,t_1]\big\},
\]
and, if so, return a certificate of this fact that can be verified in exact rational
arithmetic.
\end{problem}

\paragraph{Domain.}
As in the polynomial case (\cref{sec:Prelim}), our certificates are SOS identities on a basic compact
semialgebraic set $K$, which here must contain the trajectory $C$ and lie in $[t_0,t_1]\times\mathbb R^k$. This set can be prescribed in advance, or computed as a box, as follows.

\paragraph{A box containing the trajectory.}
Grönwall's inequality~\cite[Lemma~2.7]{Teschl2012}, applied to the integral form of~\eqref{eq:Vectorform}, gives
\begin{equation}\label{eq:NormBound}
\|X(t\mid X_0)\|_\infty\le\|X_0\|_\infty\exp\Big(\int_{t_0}^{t_1}\|A(s)\|_\infty\,ds\Big),
\qquad t\in[t_0,t_1].
\end{equation}
Here the matrix norm is the induced infinity norm. If $H$ is a rational
upper bound on $\|A(s)\|_\infty$, obtained for instance by bounding $B$
and using $q\ge1$, we can take $M=1+\|X_0\|_\infty 3^{\lceil H(t_1-t_0)\rceil}$
since $e<3$. Then $X(t\mid X_0)\in[-M,M]^k$ for all $t\in[t_0,t_1]$.

\begin{remark}
The bound $M$ is usually far from tight. Its only role is to provide a compact set containing
$C$, and any tighter rational box known to contain $C$ can be used instead, such as the one
computed in our implementation (\cref{sec:implementation}).
\end{remark}

\paragraph{Lie derivative.}
We use $\mathcal{C}^1(K)$ for functions continuously differentiable on a neighborhood of $K$, with their derivatives evaluated on $K$. 
For $v\in \mathcal{C}^1(K)$,
the \emph{Lie derivative} of $v$ along~\eqref{eq:Vectorform}, already used
in~\eqref{eq:intro-tests}, is
\begin{equation}\label{eq:Lie}
\mathcal{L}_A v(t,X):=\frac{\partial v}{\partial t}(t,X)+\nabla_X v(t,X)\cdot A(t)X.
\end{equation}
By the chain rule, $\frac{d}{dt}\,v\big(t,X(t)\big)=\mathcal{L}_Av\big(t,X(t)\big)$ for every
solution $X$ of~\eqref{eq:Vectorform}.

\paragraph{Rescaling.}
Let $c:=\frac{t_0+t_1}{2}$ and $\rho:=\frac{t_1-t_0}{2}$, and set the change of variables
\[
t=c+\rho\,\tau,\qquad X=M\,Y.
\]
Then $\tau\in[-1,1]$, $Y\in[-1,1]^k$, and $Y(\tau)=X(c+\rho\tau)/M$ solves
\begin{equation}\label{eq:rescaled}
\frac{dY}{d\tau}=\tilde A(\tau)\,Y,\qquad Y(-1)=Y_0,
\qquad\text{with}\quad \tilde A(\tau):=\rho\,A(c+\rho\tau),\quad Y_0:=X_0/M.
\end{equation}
The rescaled data
\[
\tilde A\in\mathbb{Q}(\tau)^{k\times k},\qquad
\tilde p(\tau,Y):=p(c+\rho\tau,\,MY)\in\mathbb{Q}[\tau,Y],\qquad
Y_0\in\mathbb{Q}^k
\]
are rational, with $\tilde q(\tau)=q(c+\rho\tau)\ge1$ and
$\tilde B(\tau)=\rho B(c+\rho\tau)$. The system is still linear and the problem is unchanged, since
\[
\min_{t\in[t_0,t_1]}p\big(t,X(t\mid X_0)\big)=\min_{\tau\in[-1,1]}\tilde p\big(\tau,Y(\tau\mid Y_0)\big).
\]
Moreover, writing $\phi(\tau,Y):=(c+\rho\tau,MY)$ and $\tilde v:=v\circ\phi$, we have
$\mathcal{L}_{\tilde A}\tilde v=\rho\,(\mathcal{L}_Av)\circ\phi$, where $\mathcal{L}_{\tilde A}$
is the Lie derivative along~\eqref{eq:rescaled}.
Since $\rho>0$, the signs of both inequalities in~\eqref{eq:intro-tests} are preserved, as is the
initial value.
%
Rational SOS identities transform by the same substitution in the polynomials
and the generators, with a positive rational factor $\rho$ in the second identity.

In the rescaled coordinates we write $(t,X)$ for $(\tau,Y)$ and
$X_0$ for $Y_0$. We take $K\subseteq[-1,1]^{k+1}$ containing the
rescaled trajectory and include the box
constraints
\begin{equation}\label{def:K}
g_t:=1-t^2,\qquad g_{x_j}:=1-x_j^2\quad(j=1,\dots,k)
\end{equation}
among the $g_i$. When $q\ne1$, we also include the redundant constraint
\begin{equation}\label{eq:qgen}
 g_q:=q-1\ge0.
\end{equation}
This makes the bound $q\ge1$ available in the moment relaxation and in the
exact correction. For $q=1$ all terms involving $g_q$ are omitted.

\section{Infinite-dimensional linear reformulation}\label{sec:linear}

Deciding whether $p$ is positive on $C$ amounts to deciding the sign of its minimum along the
trajectory,
\[
p^\star:=\min_{t\in[t_0,t_1]}p\big(t,X(t\mid X_0)\big).
\]
As in the polynomial case (\cref{sec:Prelim}), $p^\star$ is the value of two linear programs in
duality, one over measures and one over functions on $K$. This formulation does not require
solving the differential system, since the dynamics enter only through a differential operator,
the Lie derivative. We state the linear programs on $[t_0,t_1]$.
They apply in particular to the rescaled problem with $t_0=-1$ and $t_1=1$.

\subsection{Monotonicity along the flow.}
\if{
For $v\in \mathcal{C}^1(K)$,
the \emph{Lie derivative} of $v$ along~\eqref{eq:Vectorform} is
\[
\mathcal{L}_A v(t,X):=\frac{\partial v}{\partial t}(t,X)+\nabla_X v(t,X)\cdot A(t)X.
\]
By the chain rule, $\frac{d}{dt}\,v\big(t,X(t)\big)=\mathcal{L}_Av\big(t,X(t)\big)$ for every
solution $X$ of~\eqref{eq:Vectorform}.
}\fi

\begin{definition}\label{def:Mobo}
A continuous function $v$ on $K$ is said to be {nondecreasing along the flow} if
$s\mapsto v\big(s,X(s)\big)$ is nondecreasing on every solution segment of~\eqref{eq:Vectorform}
whose graph lies in $K$.
\end{definition}

For $v\in \mathcal{C}^1(K)$, the inequality $\mathcal{L}_Av\ge0$ on $K$ implies
this monotonicity by the chain rule.

\paragraph{The linear programs.}
For a measure $\mu\in\mathcal M_+(K)$, the adjoint $\mathcal{L}_A^*$
acts by
\[
 (\mathcal{L}_A^*\mu)(\phi):=\int_K\mathcal{L}_A\phi\,d\mu
 \qquad(\phi\in \mathcal{C}^1(K)).
\]
We identify measures with their integration functionals on $\mathcal{C}^1(K)$
and consider the following pair of infinite-dimensional linear programs in duality,
\begin{equation}\label{eq:Lp}
\begin{array}{rllccll}
\primal = & \inf_{\mu, \nu} & \int p(t, X) \, d\nu(t, X) & \geq & \dual = & \sup_{v \in \mathcal{C}^1(K)} & v(t_0, X_0) \\
& \text{s.t.} & \nu -\mathcal{L}^*_A \mu  = \delta_{(t_0, X_0)} & & & \text{s.t.} & p \geq v \text{ on } K \\
& & \mu,\nu\in\mathcal M_+(K) & & & & \mathcal{L}_A v \geq 0 \text{ on } K.
\end{array}
\end{equation}
The equality
constraint on $(\mu,\nu)$ is understood in the weak sense,
\[
\int\phi\,d\nu-\int\mathcal{L}_A\phi\,d\mu=\phi(t_0,X_0)\qquad\text{for all }\phi\in \mathcal{C}^1(K).
\]

For any $T\in[t_0,t_1]$, the occupation measure
$\mu=\int_{t_0}^T\delta_{(t,X(t\mid X_0))}\,dt$ records the time spent
in each Borel subset of $K$. Together with the terminal measure
$\nu=\delta_{(T,X(T\mid X_0))}$, it satisfies this equality by integration
of the chain rule. 

The dual has a direct interpretation. As for the constant $\lambda$ in the case of static polynomial optimization, a feasible $v$ is a lower bound for $p$, and it is moreover nondecreasing along the flow, so that
\begin{equation}\label{eq:chain}
v(t_0,X_0)\ \le\ v\big(t,X(t\mid X_0)\big)\ \le\ p\big(t,X(t\mid X_0)\big),\qquad t\in[t_0,t_1].
\end{equation}
In particular $\dual\le p^\star$, and a feasible $v$ with $v(t_0,X_0)>0$ proves that $p$ is
positive along the trajectory. Weak duality $\dual\le\primal$ follows from the same arguments,
since for feasible $(\mu,\nu)$ and $v$,
\[
\int p\,d\nu\ \ge\ \int v\,d\nu\ =\ v(t_0,X_0)+\int\mathcal{L}_Av\,d\mu\ \ge\ v(t_0,X_0).
\]
Given $(s,W) \in K$, the \emph{value function} is defined by 
\[
v^\star(s,W):=\inf_{t\in[s,t_1]}p\big(t,X(t\mid X(s)=W)\big),
\]
where $X(t\mid X(s)=W)$ is the solution of~\eqref{eq:Vectorform} with $X(s)=W$.
\begin{theorem}\label{thm:optimal}
There is no duality gap in~\eqref{eq:Lp}, that is, $\primal=\dual$. The primal value is attained
by
\[
\mu^\star:=\int_{t_0}^{t^\star}\delta_{(t,X(t\mid X_0))}\,dt,\qquad
\nu^\star:=\delta_{(t^\star,X(t^\star\mid X_0))},
\]
where $t^\star\in\arg\min_{t\in[t_0,t_1]}p\big(t,X(t\mid X_0)\big)$. If the dual is extended to continuous minorants of $p$ that are nondecreasing along the flow, its value is unchanged and is attained by $v^\star(s,W)$. 
\end{theorem}

\begin{proof}
\textit{Primal feasibility.} By construction, $\mu^\star$ and $\nu^\star$ are nonnegative
measures on $K$. For every $\phi\in \mathcal{C}^1(K)$, the chain rule gives
\[
-\int\mathcal{L}_A\phi\,d\mu^\star+\int\phi\,d\nu^\star
=-\int_{t_0}^{t^\star}\frac{d}{dt}\,\phi\big(t,X(t\mid X_0)\big)\,dt
+\phi\big(t^\star,X(t^\star\mid X_0)\big)=\phi(t_0,X_0).
\]
Thus $(\mu^\star,\nu^\star)$ is feasible, with value $p\big(t^\star,X(t^\star\mid X_0)\big)$.

\textit{Dual value.} We extend the dual problem to $\mathcal{C}^0(K)$ by relaxing $\mathcal{L}_Av\ge0$ to
the condition that $v$ is non-decreasing along the flow (\cref{def:Mobo}). By definition,
$v^\star\le p$, and by uniqueness of the flow, $v^\star$ is non-decreasing along the flow, so
$v^\star$ is feasible for this extended problem. Any other feasible $v\in \mathcal{C}^0(K)$
satisfies~\eqref{eq:chain}, and taking the infimum over $t$ on the right-hand side gives
$v(t_0,X_0)\le v^\star(t_0,X_0)$. Thus $v^\star$ is optimal for the extended problem.

However, $v^\star$ generally lacks $\mathcal{C}^1$ regularity (\cref{rem:notC1}) and is therefore not
feasible for the original dual problem. To show that $v^\star(t_0,X_0)$ is still the supremum
$\dual$ of the original problem, let $\varepsilon>0$ and
\[
v^\star_\varepsilon(t,X):=v^\star(t,X)-\varepsilon(1+t_1-t).
\]
Then $v^\star_\varepsilon\le p-\varepsilon$, and $v^\star_\varepsilon$ increases along the flow
at rate at least $\varepsilon$. Since $v^\star$ is Lipschitz, a convolution
argument~\cite[Appendix~D]{fantuzzi2020bounding} gives $v_\varepsilon\in \mathcal{C}^1(K)$ with $\|v_\varepsilon-v^\star_\varepsilon\|_\infty<\varepsilon$
that is still non-decreasing along the flow. Hence $v_\varepsilon<p$ and
$\mathcal{L}_Av_\varepsilon\ge0$, so $v_\varepsilon$ is feasible for the original dual problem,
and
\[
\dual\ \ge\ v_\varepsilon(t_0,X_0)\ \ge\ v^\star_\varepsilon(t_0,X_0)-\varepsilon
\ =\ v^\star(t_0,X_0)-\varepsilon(2+t_1-t_0).
\]
Letting $\varepsilon\to0$ gives $\dual\ge v^\star(t_0,X_0)$. Conversely, every feasible
$v\in \mathcal{C}^1(K)$ is feasible for the extended problem, so $\dual\le v^\star(t_0,X_0)$. Therefore
$\dual=v^\star(t_0,X_0)$.

\textit{Complementarity.} Since $t^\star$ minimizes $p$ along the trajectory, $v^\star=p=p^\star$
on the support of $\nu^\star$, so $\int(p-v^\star)\,d\nu^\star=0$. By definition,
$v^\star(t_0,X_0)=p^\star$ as well, so
\[
\int\mathcal{L}_Av^\star\,d\mu^\star
=\int_{t_0}^{t^\star}\frac{d}{dt}\,v^\star\big(t,X(t\mid X_0)\big)\,dt
=v^\star\big(t^\star,X(t^\star\mid X_0)\big)-v^\star(t_0,X_0)=0.
\]
So $(\mu^\star,\nu^\star)$ and $v^\star$ are feasible and complementary, hence optimal, and
$\primal=\dual=\int p\,d\nu^\star=v^\star(t_0,X_0)$.
\end{proof}

The equality $\dual=p^\star$ is the minimization version, for a single initial condition,
of~\cite[Theorem~2.1]{fantuzzi2020bounding}, which follows from the results
of~\cite{lewis1980relaxation}.

\begin{remark}\label{rem:notC1}
In general, the value function $v^\star$ is not of class $\mathcal{C}^1$. Consider the equation
$\dot x=x$, whose solution with $x(s)=y$ is $x(t)=ye^{t-s}$, and $p(t,x)=x-\frac{1}{4e}$ on the
domain $[0,1]\times[-\frac12,\frac12]$. Since $t\mapsto ye^{t-s}$ is nondecreasing for $y\ge0$
and non-increasing for $y<0$, we obtain
\[
v^\star(s,y)=\min_{t\in[s,1]}\Big(ye^{t-s}-\frac{1}{4e}\Big)=
\begin{cases}
y-\frac{1}{4e} & \text{if } y\ge0,\\[2pt]
ye^{1-s}-\frac{1}{4e} & \text{if } y<0.
\end{cases}
\]
For $s<1$, the partial derivative $\partial_yv^\star$ does not exist at $y=0$, since
$\partial_yv^\star(s,0^+)=1$ and $\partial_yv^\star(s,0^-)=e^{1-s}$.
\end{remark}

\paragraph{Positivity and duality.}
The following is a direct consequence of \cref{thm:optimal}.

\begin{corollary}\label{certif}
We have $p\ge0$ on $C$ if and only if $\dual\ge0$. If $p\ge0$ on $C$, the value function
$v^\star$ satisfies $v^\star\le p$ on $K$, is nondecreasing along the flow, and
$v^\star(t_0,X_0)=p^\star\ge0$. If $p<0$ somewhere on $C$, the primal solution $\nu^\star$ is
supported at a point $\big(t^\star,X(t^\star\mid X_0)\big)$ where $p<0$.
\end{corollary}

\begin{proof}
All statements follow from $\dual=p^\star$ and the description of $v^\star$ and $\nu^\star$ in
\cref{thm:optimal}.
\end{proof}

The case $p^\star>0$ of \cref{certif} is the starting point of our method. Then $\dual>0$, so
the dual has a feasible solution $v$ with $v(t_0,X_0)>0$, which certifies positivity
by~\eqref{eq:chain}. \Cref{sec:relax} searches for such a $v$ among polynomials. 

\section{Numerical certificates by semidefinite programming}\label{sec:relax}

From now on we work with the rescaled system~\eqref{eq:rescaled} on
$[-1,1]$, i.e., we assume that $t_0=-1$, $t_1=1$ and $X_0$ is
the rescaled initial state. In particular, $v(t_0,X_0)=v(-1,X_0)$.

The value function $v^\star$ lies in the infinite-dimensional space $\mathcal{C}^0(K)$ and has no closed
form in general. As in the polynomial case (\cref{sec:Prelim}), the moment-SOS
hierarchy~\cite{henrion2020moment} searches instead for a polynomial $v$ of
bounded degree, with the two inequalities of the dual problem in~\eqref{eq:Lp} written as SOS
identities. 
Assuming that $p>0$ on $C$ (\cref{sec:props}), we obtain a sequence of semidefinite programs (\cref{sec:SDP}) that provide a nonnegativity certificate for $p$ on $C$. 

\subsection{The SDP relaxations}\label{sec:SDP}

When $A$ is polynomial, the Lie derivative $\mathcal{L}_Av$ is a
polynomial for every polynomial $v$. In general, since $A=B/q$ and
$q\ge1$, we use the equivalent inequality
\[
 q\,\mathcal{L}_Av=q\,\partial_t v+\nabla_X v\cdot B(t)X\ge0.
\]
On the measure side, substitute $q\,d\mu$ for $d\mu$ 
in~\eqref{eq:Lp}, leaving $\nu$ and the objective unchanged.
This substitution is reversible since $q$ is bounded above and away
from zero. The Liouville equation becomes
\[
 \int\phi\,d\nu-\int q\,\mathcal{L}_A\phi\,d\mu=\phi(-1,X_0)
 \qquad(\phi\in \mathcal{C}^1(K)).
\]

We set
\[
 d_A:=\max\{0,\deg q-1,\max_{i,j}\deg B_{ij}\},\qquad
 d_i:=\lceil\deg g_i/2\rceil .
\]
Then $\deg(q\,\mathcal{L}_Av)\le\deg v+d_A$. Let $r_0$ be the smallest
positive integer such that $2r_0\ge\max\{\deg p,d_A+1,2\max_i d_i\}$.
In particular, $2r-d_A\ge1$. 
Later on, we will index semidefinite programs by a \emph{relaxation order} $r\ge r_0$. 

\paragraph{Dual SOS strengthening.}
At order $r$, we strengthen the dual constraints of the dual program $\dual$ from~\eqref{eq:Lp}, as in \cref{sec:Prelim},
\begin{equation}\label{sos}
\begin{array}{rcll}
\dual_r &=& \sup_{v \in \R[t,X]} & v(t_0,X_0) \\[0.3em]
& & \mathrm{s.t.} &
p-v \in \mathcal{Q}(g)_r \\[0.5em]
& & &
q\,\mathcal{L}_A v \in \mathcal{Q}(g)_r,\\[0.5em]
& & & \deg v \leq 2r-d_A.
\end{array}
\end{equation}
As in \cref{sec:Prelim}, Gram matrices turn~\eqref{sos} into an SDP.

\paragraph{Moment relaxation.}
The dual semidefinite program of~\eqref{sos} is the moment relaxation of the primal
problem $\primal$ from~\eqref{eq:Lp}. 
As in \cref{sec:Prelim}, we replace the two measures by
pseudo-moment sequences $y^\mu$ and $y^\nu$ up to degree $2r$. We test the weak
equation on the monomials $w_\alpha$ of degree at most $2r-d_A$, so
that all the required moments are available. This gives
\begin{equation}\label{mom}
\begin{array}{rcll}
\primal_r & = & \inf_{y^\mu, y^\nu} & L_{y^\nu}(p) \\
& & \text{s.t.} &
M_r(y^\mu),\ M_r(y^\nu) \succeq 0,\quad M_{r-d_i}(g_i\, y^\mu),\ M_{r-d_i}(g_i\, y^\nu) \succeq 0, \\[0.2em]
& & &
L_{y^\nu}(w_\alpha) - L_{y^\mu}(q\,\mathcal{L}_A w_\alpha) = w_\alpha(t_0,X_0)
\quad \text{for all } |\alpha| \le 2r-d_A,
\end{array}
\end{equation}
where the localizing constraints hold for $i=1,\ldots,m$. 
By duality, the latter equations correspond to the free coefficients of $v$
in~\eqref{sos}.

\if{
As $r$ grows, the feasible set of~\eqref{sos} grows and the constraints of~\eqref{mom} get
stronger. Moreover, after the above change of measure, the moments of
feasible measures of~\eqref{eq:Lp} are feasible for~\eqref{mom}.
For feasible points of the two SDPs, testing the moment equations with $v$ gives
\[
 L_{y^\nu}(p)-v(t_0,X_0)
 =L_{y^\nu}(p-v)+L_{y^\mu}(q\,\mathcal{L}_Av)\ge0,
\]
since both functionals are nonnegative on $\mathcal{Q}(g)_r$. 
}\fi
By \cref{thm:optimal},
the relaxed values satisfy
\[
\dual_r\le\dual_{r+1}\le\dual=p^\star,\qquad
\primal_r\le\primal_{r+1}\le\primal=p^\star,\qquad
\dual_r\le\primal_r.
\]
If $\dual_r>0$, then by definition of the supremum, \eqref{sos} has a feasible $v$ that is also feasible for~\eqref{eq:Lp}, so $v(t_0,X_0)>0$ certifies the positivity of $p$ on $C$ by~\eqref{eq:chain}. 

\subsection{Convergence and attainment}\label{sec:props}

We now show that the box constraints~\eqref{def:K}, which are no restriction after the
rescaling of \cref{sec:reduction}, make the relaxations well behaved.

\begin{proposition}\label{prop:relaxations}
For every relaxation order $r\ge r_0$, the following properties hold.
\begin{enumerate}
\setlength{\itemsep}{1pt}
\setlength{\parsep}{0pt}
\item[(1)] The moment relaxation~\eqref{mom} attains its infimum $\primal_r$.
\item[(2)] There is no duality gap, that is, $\primal_r=\dual_r$.
\item[(3)] If $K$ has a non-empty interior, then the truncated quadratic module $\mathcal{Q}(g)_r$ is closed.
\end{enumerate}
\end{proposition}

\begin{proof}
For (1), the feasible set of~\eqref{mom} is non-empty by \cref{thm:optimal}
and the change of measure in \cref{sec:SDP}. It is closed, since the set of positive semidefinite
matrices is closed and the remaining constraints are linear equations. It therefore suffices to
show that it is bounded. 
By using nonnegativity of the principal minors of size 2 of the moment matrices, it is enough to bound the diagonal moments $y_{2\alpha}$, which we do by induction on $|\alpha|$.
The proof is similar to that of \cite[Lemma~5]{tacchi2022convergence}. 

For $|\alpha|=0$, the moments are bounded by testing the last constraint of~\eqref{mom} on $w=1$
and $w=t$. Indeed, since $\mathcal{L}_A1=0$, the former gives $L_{y^\nu}(1)=1$. Since $q\,\mathcal{L}_At=q$
and $t_0=-1$, the latter gives $L_{y^\nu}(t) - L_{y^\mu}(q) = -1$. Thus, 
\[
 0\le L_{y^\mu}(1)\le L_{y^\mu}(q)=1+L_{y^\nu}(t)\le 1+ L_{y^\nu}(1) = 2.
\]
The middle inequality uses the localizing constraint for $q-1$ when $q\ne1$.
The bound $L_{y^\nu}(t)\le L_{y^\nu}(1)$ follows by applying $L_{y^\nu}$ to
$1-t=\tfrac12(1-t)^2+\tfrac12(1-t^2)$. 

For the induction step, note that the other constraints of~\eqref{mom} are the same for $y^\mu$
and $y^\nu$, so we write $y$ for either. Let $|\alpha|\le r-1$, write $x_0:=t$, and consider the
box constraints $g_{x_j}=1-x_j^2$ for $j=0,\dots,k$. The diagonal entries of
$M_{r-1}(g_{x_j}\,y)\succeq0$ and $M_r(y)\succeq0$ are nonnegative, so
\[
0\le y_{2\alpha+2e_j}\le y_{2\alpha},\qquad j=0,\dots,k,
\]
so the diagonal moments of degree $2|\alpha|+2$ are bounded whenever those of degree
$2|\alpha|$ are.

For (2), the feasible set is non-empty and compact, so there is no duality
gap by~\cite[Corollary~1]{trnovska2005strong}. 
Finally, (3) follows from the non-empty
interior assumption by~\cite[Lemma~4.1.1]{marshall2008positive}.
\end{proof}
The next proposition is known for peak estimation~\cite{miller2021recovery,fantuzzi2020bounding}, which bounds a
polynomial along all trajectories starting from a given set of initial conditions,
and~\eqref{eq:Lp} is the special case where this set is the single point $X_0$.
\begin{proposition}\label{prop:convergence}
We have $\dual_r\to p^\star$ as $r\to\infty$.
\end{proposition}

\begin{proof}
The arguments of~\cite[Section~5.5]{miller2021recovery}, adapted to the present setting, show
that the moment relaxations converge to the infinite-dimensional primal problem, that is,
$\primal_r\to\primal$ as $r\to\infty$. Since $\dual_r=\primal_r$ by \cref{prop:relaxations}
and $\primal=p^\star$ by \cref{thm:optimal}, it follows that $\dual_r\to p^\star$.
\end{proof}
\if{
\begin{proof}
We give the moment argument for peak estimation~\cite{miller2021recovery}
in the present setting. Choose an optimal pair of pseudo-moment arrays
at each order. The bounds in the proof of \cref{prop:relaxations} are
independent of $r$, so a diagonal subsequence converges entrywise.
Each limiting functional $L$ is nonnegative on every $\mathcal{Q}(g)_r$.
For any polynomial $f\ge0$ on $K$, \cref{thm:putinar} applies to
$f+\varepsilon$ for every $\varepsilon>0$, so $L(f)\ge0$.
Consequently $|L(f)|\le L(1)\|f\|_{\infty,K}$ for every polynomial $f$.
By polynomial density and the Riesz representation theorem the two
limits are the moments of measures $\mu,\nu$ on $K$.

Every polynomial test occurs in~\eqref{mom} from some order on.
Passing to the limit gives the weak equation for these tests.
It also holds for $\mathcal{C}^1(K)$ tests by uniform polynomial approximation
of a function and its first derivatives together. Indeed, one can
first extend the function to the box using a smooth cutoff equal to
one near $K$, then use multivariate Bernstein polynomials.
Thus $(q\mu,\nu)$ is feasible in~\eqref{eq:Lp}. As $p$ is polynomial,
\[
 \primal\le\int p\,d\nu=\lim_{r\to\infty}\primal_r\le\primal,
\]
where the limit exists by monotonicity.
Since $\dual_r=\primal_r$ by \cref{prop:relaxations}
and $\primal=p^\star$ by \cref{thm:optimal}, it follows that $\dual_r\to p^\star$.
\end{proof}
}\fi

\begin{proposition}\label{prop:dualattain}
Assume that $K$ has non-empty interior and that no non-zero polynomial vanishes identically on
the trajectory $C$. Then, for every relaxation order $r\ge r_0$, the supremum $\dual_r$
of~\eqref{sos} is attained.
\end{proposition}

\begin{proof}
Let us denote by $\mathcal{F}_r$ the feasible set
 of~\eqref{sos} at relaxation order $r$. 
Identify each polynomial with its coefficient vector, so that $\mathcal{F}_r$ lies in a finite-dimensional space, and let $(v_j)$ be a
maximizing sequence, that is, $v_j\in\mathcal{F}_r$ and $v_j(t_0,X_0)\to\dual_r$. Since $\mathcal{Q}(g)_r$
is closed (\cref{prop:relaxations}), so is $\mathcal{F}_r$, and it suffices to show that
$(v_j)$ is bounded. A convergent subsequence then has a limit in $\mathcal{F}_r$ attaining
$\dual_r$.

Suppose instead that $(v_j)$ is unbounded. Up to a subsequence, $\|v_j\|\to\infty$ and
$u_j:=v_j/\|v_j\|$ converges to some $u$ with $\|u\|=1$. Dividing the constraints
of~\eqref{sos} by $\|v_j\|$ and passing to the limit, using $q>0$, gives $u\le0$ and $\mathcal{L}_Au\ge0$ on $K$,
and $u(t_0,X_0)=0$. 

These three properties force $u$ to vanish on $C$. Indeed, $\psi(t):=u\big(t,X(t\mid X_0)\big)$
satisfies $\psi(t_0)=0$ and $\dot\psi=\mathcal{L}_Au\ge0$, so $\psi\ge0$, while $u\le0$ gives
$\psi\le0$. Thus $u$ vanishes on $C$, and $u=0$ by assumption, contradicting $\|u\|=1$.
\end{proof}

\begin{remark}\label{rem:relation}
The assumption of \cref{prop:dualattain} may fail, for instance when the coordinates of $X$
satisfy a polynomial relation on $C$. For $x(t)=\sin(t+1)$, we have $X=(x,\dot x)$, and
$u:=x_1^2+x_2^2-1$ vanishes on $C$ and satisfies $\mathcal{L}_Au=0$. Hence, if $v$ is feasible
for~\eqref{sos}, so is $v-a\,u^2$ for every $a\ge0$ (provided $\deg u^2\le 2r-d_A$), with the
same value $v(t_0,X_0)$. The feasible set thus contains unbounded directions along which the
objective is constant, and maximizing sequences may be unbounded.
Two examples of \cref{tab:examples} satisfy polynomial relations,
although we did not observe unbounded maximizing sequences. In any case, the optimum is not needed for certification, since any feasible $v$ with $v(t_0,X_0)>0$ suffices, and such a $v$ exists for $r$ large enough when $p>0$ on $C$ (\cref{prop:convergence}).
\end{remark}
\if{
\paragraph{Numerical solutions are not certificates.}
In practice, SDP solvers return $v$ and the Gram matrices of the $s_i$ and $z_i$ in floating
point. The identities of~\eqref{sos} then hold only up to the solver precision, and the Gram
matrices are positive semidefinite only up to rounding errors, so they may have small negative
eigenvalues. Thus, the numerical output does not prove $p>0$ on $C$. The residuals of the identities can be of the order of the minimum $p^\star$ itself.
}\fi

\section{Exact SOS certificates}\label{sec:exact}

An SDP solver returns a floating-point solution of~\eqref{sos}, which is not a proof: the SOS
identities hold only up to the solver precision, the Gram matrices may have small negative
eigenvalues, and these errors can be comparable to $p^\star$ itself. This section turns such a
solution into an exact certificate, checked in rational arithmetic. We first make the Gram
matrices of~\eqref{sos} explicit (\cref{sec:gram}), then describe three exact operations on them
(\cref{sec:tools}), which \cref{alg:exact} combines (\cref{sec:roundproject}). \Cref{thm:exact}
shows that this succeeds whenever $p>0$ on $C$.

\subsection{Gram matrices of the two identities}\label{sec:gram}

Fix an order $r\ge r_0$ and let $b:=b_r$, of length $N:=\binom{k+1+r}{r}$. For $i=1,\dots,m$, let
$b_i:=b_{r-d_i}$, of length $N_i$. We write $\mathbb{S}^n$ for the space of real symmetric
$n\times n$ matrices and $I_n$ for the identity matrix. As in \cref{sec:Prelim}, the two
constraints of~\eqref{sos} are expressed with Gram matrices $S_0,Z_0\in\mathbb{S}^N$ and
$S_i,Z_i\in\mathbb{S}^{N_i}$, $i=1,\dots,m$:
\begin{equation}\label{eq:sos}
p-v=b^\top S_0\,b+\sum_{i=1}^m g_i\,b_i^\top S_i\,b_i,\qquad
q\,\mathcal{L}_Av=b^\top Z_0\,b+\sum_{i=1}^m g_i\,b_i^\top Z_i\,b_i .
\end{equation}
The unknowns of the SDP are the coefficients of $v$ and these $2(m+1)$ matrices, which must be
positive semidefinite and satisfy the linear equations obtained by matching coefficients
in~\eqref{eq:sos}. We call $S_0$ and $Z_0$ the \emph{free blocks}, as they multiply no
constraint, and $S_i,Z_i$ with $i\ge1$ the \emph{multiplier blocks}. The free blocks can absorb
any coefficient error. Indeed, every monomial of degree at most $2r$ is a product of two entries
of $b$, so every polynomial $f$ of degree at most $2r$ has Gram matrices, forming the affine space
\[
\mathcal{A}_f:=\{G\in\mathbb{S}^N\mid f=b^\top G\,b\}.
\]
A solver returns approximate $v$, $S_i$ and $Z_i$, for which~\eqref{eq:sos} holds only
approximately. We seek instead the following.

\begin{definition}\label{def:exact}
An \emph{exact certificate} at order $r$ is a tuple $\big(v,(S_i)_{i=0}^m,(Z_i)_{i=0}^m\big)$,
where $v\in\mathbb{Q}[t,X]$ has degree at most $2r-d_A$, the matrices $S_i$ and $Z_i$ are
rational and positive semidefinite, and both identities~\eqref{eq:sos} hold exactly. Its
\emph{value} is $v(-1,X_0)$.
\end{definition}

An exact certificate is checked by expanding~\eqref{eq:sos} in rational arithmetic and by an
exact $LDL^\top$ factorization of each matrix. It is feasible for~\eqref{sos}, so it proves
$p\ge v(-1,X_0)$ on $C$ by~\eqref{eq:chain}, and $p>0$ on $C$ if its value is positive.

\subsection{Three exact operations}\label{sec:tools}

For $\kappa\in\mathbb{N}$, we write $\lfloor\cdot\rceil_\kappa$ for rounding each coefficient of
a polynomial, or each entry of a matrix, to the nearest element of $10^{-\kappa}\mathbb{Z}$.

\paragraph{Rounding a multiplier block.}
For $G\in\mathbb{S}^n$, set the negative eigenvalues of $G$ to zero, factor the result as
$FF^\top$ with $F$ real, and put
\[
\operatorname{psd}_\kappa(G):=\lfloor F\rceil_\kappa\,\lfloor F\rceil_\kappa^\top .
\]
This matrix is rational and positive semidefinite by construction. It is close to $G$ when $G$
is close to a positive semidefinite matrix and $\kappa$ is large. The identities~\eqref{eq:sos}
are perturbed, but the free blocks absorb the perturbation.

\paragraph{Projecting a free block.}
For a polynomial $f=\sum_\gamma f_\gamma w_\gamma\in\mathbb{Q}[t,X]$ of degree at most $2r$ and a
rational $G\in\mathbb{S}^N$, the orthogonal projection of $G$ onto $\mathcal{A}_f$ for the
Frobenius norm is~\cite{10.1016/j.tcs.2008.09.025}
\[
\Pi(G,f)_{\alpha\beta}:=G_{\alpha\beta}-\frac{1}{n_\gamma}\Big(\sum_{\alpha'+\beta'=\gamma}
G_{\alpha'\beta'}-f_\gamma\Big),\qquad \gamma=\alpha+\beta,
\]
where the sum runs over the $n_\gamma$ ordered pairs $(\alpha',\beta')$ with
$|\alpha'|,|\beta'|\le r$ and $\alpha'+\beta'=\gamma$. The entries indexed by these pairs must
sum to $f_\gamma$, and the projection subtracts the same correction from each of them. Hence
$\Pi(G,f)$ is a rational Gram matrix of $f$, obtained by rational operations only. It is positive
semidefinite when $G$ lies far enough inside the cone of positive semidefinite
matrices~\cite{10.1016/j.tcs.2008.09.025}, but in general it may have small negative eigenvalues.

\paragraph{Shifting a free block.}
Small negative eigenvalues of a free block are removed by adding $\eta I_N$ for some $\eta\ge0$.
This adds $\eta\,b^\top b$ to the represented polynomial, which the box
constraints~\eqref{def:K} turn into a constant.

\begin{lemma}\label{lem:lift}
Write $x_0:=t$, so that the box constraints~\eqref{def:K} are $g_{x_j}=1-x_j^2$ for
$j=0,\dots,k$. Then
\[
N=b^\top I_N\,b+\sum_{j=0}^{k}g_{x_j}\,b_{r-1}^\top D_j\,b_{r-1},
\]
where $D_0,\dots,D_k$ are explicit diagonal matrices with nonnegative integer entries, given
by~\eqref{eq:sigma} below.
\end{lemma}

\begin{proof}
This identity is shown in~\cite{naceur2025certified} for box constraints in the non-commutative
setting. In our commutative setting, it takes a simpler explicit form, which we derive monomial
by monomial. For one variable, the telescoping identity
\[
1=x_j^{2a}+\sum_{i=0}^{a-1}x_j^{2i}\,g_{x_j}
\]
generalizes $1=x_j^2+g_{x_j}$. For a monomial $w_\alpha$, write $m_j:=x_j^{2\alpha_j}$.
Telescoping once more, $1-\prod_jm_j=\sum_j\big(\prod_{l<j}m_l\big)(1-m_j)$, and applying the
one-variable identity to each $1-m_j$ gives
\begin{equation}\label{eq:onemonomial}
1=w_\alpha^2+\sum_{j=0}^{k}\sigma_{\alpha,j}\,g_{x_j},\qquad
\sigma_{\alpha,j}:=\Big(\prod_{l<j}x_l^{2\alpha_l}\Big)\sum_{i=0}^{\alpha_j-1}x_j^{2i}.
\end{equation}
Each $\sigma_{\alpha,j}$ is a sum of squares of monomials of degree at most $|\alpha|-1$. For
instance, for $w_\alpha=t\,x_1^2$,
\[
1=t^2x_1^4+(1-t^2)+t^2(1+x_1^2)(1-x_1^2).
\]
Summing~\eqref{eq:onemonomial} over the $N$ monomials of $b$, and using
$\sum_{|\alpha|\le r}w_\alpha^2=b^\top I_N\,b$, gives
$N=b^\top I_N\,b+\sum_j\sigma_j\,g_{x_j}$ with
\begin{equation}\label{eq:sigma}
\sigma_j:=\sum_{|\alpha|\le r}\sigma_{\alpha,j}=b_{r-1}^\top D_j\,b_{r-1},
\end{equation}
where the diagonal entry of $D_j$ indexed by $\beta$ is the coefficient of $w_\beta^2$ in
$\sigma_j$, a nonnegative integer.
\end{proof}

By \cref{lem:lift}, for every $G\in\mathbb{S}^N$ and $\eta\ge0$,
\begin{equation}\label{eq:shiftblock}
b^\top G\,b+\eta N=b^\top(G+\eta I_N)\,b+\eta\sum_{j=0}^k g_{x_j}\,b_{r-1}^\top D_j\,b_{r-1}.
\end{equation}
After shifting both free blocks, the right-hand sides of~\eqref{eq:sos} thus represent
$p-v+\eta N$ and $q\,\mathcal{L}_Av+\eta N$. Since $v$ appears in both identities, both constants
must come from a single change of $v$. As $q\,\mathcal{L}_At=q$, the polynomial
$v_\eta:=v-\eta N(2-t)$ satisfies
\begin{equation}\label{eq:shift}
p-v_\eta=(p-v)+\eta N+\eta N(1-t),\qquad
q\,\mathcal{L}_Av_\eta=q\,\mathcal{L}_Av+\eta N+\eta N(q-1).
\end{equation}
The last terms lie in the quadratic module, since $1-t=\frac12(1-t)^2+\frac12\,g_t$ and
$q-1=g_q$ by~\eqref{eq:qgen}. The price is a loss of $3\eta N$ in the value, since
$v_\eta(-1,X_0)=v(-1,X_0)-3\eta N$.

\subsection{The algorithm}\label{sec:roundproject}

\Cref{alg:exact} combines the three operations. In its last step, $e_1$ and $e_t$ denote the unit
vectors, of the appropriate size, indexed by the monomials $1$ and $t$, so that
$(1-t)^2=b^\top(e_1-e_t)(e_1-e_t)^\top b$. We write $S_{x_j},Z_{x_j}$ for the blocks of the box
constraint $g_{x_j}$, $j=0,\dots,k$, and $S_q,Z_q$ for those of $g_q$.

\begin{algorithm}\label{alg:exact}
~\\
\textbf{Input:} an approximate solution $\big(v,(S_i)_{i=0}^m,(Z_i)_{i=0}^m\big)$
of~\eqref{sos} at order $r$, and a rounding precision $\kappa\in\mathbb{N}$.\\
\textbf{Output:} an exact certificate $\big(v_\eta,(\hat S_i)_{i=0}^m,(\hat Z_i)_{i=0}^m\big)$.
\begin{enumerate}
\item Round $v$: $\tilde v:=\lfloor v\rceil_\kappa$.
\item Round the multiplier blocks: $\tilde S_i:=\operatorname{psd}_\kappa(S_i)$ and
$\tilde Z_i:=\operatorname{psd}_\kappa(Z_i)$ for $i=1,\dots,m$.
\item Compute the residuals exactly:
\[
s_0:=p-\tilde v-\sum_{i=1}^m g_i\,b_i^\top\tilde S_i\,b_i,\qquad
z_0:=q\,\mathcal{L}_A\tilde v-\sum_{i=1}^m g_i\,b_i^\top\tilde Z_i\,b_i .
\]
\item Project the free blocks: $\tilde S_0:=\Pi\big(\lfloor S_0\rceil_\kappa,s_0\big)$ and
$\tilde Z_0:=\Pi\big(\lfloor Z_0\rceil_\kappa,z_0\big)$.
\item Choose a rational $\eta\ge0$ such that $\tilde S_0+\eta I_N\succeq0$ and
$\tilde Z_0+\eta I_N\succeq0$.
\item Return $v_\eta:=\tilde v-\eta N(2-t)$, the free blocks
\[
\hat S_0:=\tilde S_0+\eta I_N+\tfrac{\eta N}{2}(e_1-e_t)(e_1-e_t)^\top,\qquad
\hat Z_0:=\tilde Z_0+\eta I_N,
\]
and the multiplier blocks
\[
\hat S_{x_0}:=\tilde S_{x_0}+\eta D_0+\tfrac{\eta N}{2}e_1e_1^\top,\qquad
\hat S_{x_j}:=\tilde S_{x_j}+\eta D_j\ (j\ge1),\qquad
\hat Z_{x_j}:=\tilde Z_{x_j}+\eta D_j\ (j\ge0),
\]
$\hat Z_q:=\tilde Z_q+\eta N e_1e_1^\top$ if $q\ne1$, and $\hat S_i:=\tilde S_i$,
$\hat Z_i:=\tilde Z_i$ for the other blocks.
\end{enumerate}
\end{algorithm}

In Step~5, the larger of the maximal absolute row sums of $\tilde S_0$ and $\tilde Z_0$ is always
a valid shift, since by Gershgorin's theorem~\cite[Theorem~6.1.1]{HornJohnson2013} the eigenvalues
of a matrix are bounded in absolute value by its maximal absolute row sum. Smaller shifts can be
found by bisection, testing positive semidefiniteness exactly by a rational $LDL^\top$ factorization.

\begin{proposition}\label{prop:lift}
For every input, and every $\eta$ as in Step~5, \cref{alg:exact} returns an exact certificate.
Consequently,
\[
p\big(t,X(t\mid X_0)\big)\ \ge\ v_\eta(-1,X_0)=\tilde v(-1,X_0)-3\eta N\qquad
\text{for all }t\in[-1,1].
\]
\end{proposition}

\begin{proof}
By Steps~3 and~4, $s_0=b^\top\tilde S_0\,b$ and $z_0=b^\top\tilde Z_0\,b$, so~\eqref{eq:sos}
holds exactly for $\tilde v$ with the rational matrices $\tilde S_i,\tilde Z_i$.
Apply~\eqref{eq:shift} with $v=\tilde v$, then~\eqref{eq:shiftblock} with $G=\tilde S_0$ and
$G=\tilde Z_0$, and write $\eta N(1-t)=\frac{\eta N}{2}\,b^\top(e_1-e_t)(e_1-e_t)^\top b
+\frac{\eta N}{2}\,g_t$ and $\eta N(q-1)=\eta N\,g_q$. Collecting the terms by generator
gives~\eqref{eq:sos} for $v_\eta$ with the matrices of Step~6. These matrices are rational. They
are positive semidefinite, since $\tilde S_0+\eta I_N$ and $\tilde Z_0+\eta I_N$ are by Step~5,
$\tilde S_i$ and $\tilde Z_i$ with $i\ge1$ are by Step~2, and the added terms are. Finally,
$\deg v_\eta\le2r-d_A$ since $2r-d_A\ge1$. Hence the output is an exact certificate, and the
bound follows from~\eqref{eq:chain}.
\end{proof}

\subsection{Main result}\label{sec:mainthm}

\Cref{alg:exact} always returns an exact certificate, whatever the accuracy of the SDP solver and
the precision $\kappa$ (\cref{prop:lift}). Accuracy only matters for the value $v_\eta(-1,X_0)$
to be positive, which \cref{thm:exact} shows is always possible when $p>0$ on $C$.

\begin{theorem}\label{thm:exact}
If $p>0$ on $C$, then an exact certificate with positive value exists and can be computed.
\end{theorem}

\begin{proof}
By \cref{prop:convergence}, $\dual_r>0$ for some order $r$. By definition of the supremum,
\eqref{sos} then has a feasible point
$P^\circ=\big(v^\circ,(S_i^\circ)_{i=0}^m,(Z_i^\circ)_{i=0}^m\big)$, with positive
semidefinite Gram matrices and value $\beta:=v^\circ(-1,X_0)>0$. No optimizer is needed. Fix a
rational $\eta$ with $0<\eta<\beta/(6N)$.

\textit{Stability of \cref{alg:exact}.} We show that every input close enough to $P^\circ$
yields an exact certificate with positive value, provided $\kappa$ is large enough. Let
$P=\big(v,(S_i),(Z_i)\big)$ be an input with $\|P-P^\circ\|\le\delta$, where $\|\cdot\|$ is the
Euclidean norm of all coefficients and entries. Below, $O(\cdot)$ hides constants that depend
only on $P^\circ$ and on the data of the problem.
\begin{itemize}
\item Step~1: rounding moves each coefficient by at most $10^{-\kappa}$, so
$\|\tilde v-v^\circ\|=O(\delta+10^{-\kappa})$.
\item Step~2: setting the negative eigenvalues of $S_i$ to zero is the orthogonal projection onto
the cone of positive semidefinite matrices, which is $1$-Lipschitz and fixes $S_i^\circ$. Any
factor $F$ of the result satisfies $\|F\|^2=\operatorname{tr}(FF^\top)$, which is bounded near
$P^\circ$, so rounding $F$ perturbs $FF^\top$ by $O(10^{-\kappa})$. Hence
$\|\tilde S_i-S_i^\circ\|=O(\delta+10^{-\kappa})$ for $i\ge1$, and similarly for $\tilde Z_i$.
\item Step~3: $s_0$ and $z_0$ are affine in $\tilde v$, $\tilde S_i$ and $\tilde Z_i$. At
$P^\circ$ they equal $b^\top S_0^\circ b$ and $b^\top Z_0^\circ b$, by~\eqref{eq:sos}.
\item Step~4: $\Pi$ is affine in both arguments, and $\Pi(S_0^\circ,b^\top S_0^\circ b)=S_0^\circ$
since $S_0^\circ$ is a Gram matrix of $b^\top S_0^\circ b$. Hence
$\|\tilde S_0-S_0^\circ\|=O(\delta+10^{-\kappa})$, and similarly for $\tilde Z_0$.
\end{itemize}
Choose $\delta>0$ and $\kappa_0$ such that, for $\kappa\ge\kappa_0$, these bounds give
$\|\tilde S_0-S_0^\circ\|<\eta$, $\|\tilde Z_0-Z_0^\circ\|<\eta$ and $\tilde v(-1,X_0)>\beta/2$.
Since $S_0^\circ\succeq0$, Weyl's inequality gives
$\lambda_{\min}(\tilde S_0+\eta I_N)\ge\eta-\|\tilde S_0-S_0^\circ\|>0$, and similarly for
$\tilde Z_0$. Thus $\eta$ satisfies Step~5, and by \cref{prop:lift} the output is an exact
certificate with value $\tilde v(-1,X_0)-3\eta N>\beta/2-\beta/2=0$.

\textit{Increasing the accuracy of the SDP solver.} In practice, \eqref{sos} is solved at this
order with increasing accuracy. If the outputs of the solver converge to a feasible point with
positive value, for instance to an optimal solution, which exists under the assumptions of
\cref{prop:dualattain}, the stability argument applies to this point in place of $P^\circ$.
Hence, once the accuracy of the solver and the rounding precision $\kappa$ are high enough,
\cref{alg:exact} returns an exact certificate with positive value.

\textit{Computability.} This conclusion does not depend on the behavior of a numerical solver.
Steps~3 to~6 only involve rational data, namely $\tilde v$, rational factors defining
$\tilde S_i,\tilde Z_i$ for $i\ge1$, rational matrices in place of $\lfloor S_0\rceil_\kappa$
and $\lfloor Z_0\rceil_\kappa$, and $\eta$. Enumerate the orders and these rational data by
increasing encoding length, and test exactly, for each trial, whether $\eta$ satisfies Step~5 and
whether the value is positive. Since rational data approximate $P^\circ$ arbitrarily well, the
stability argument shows that this enumeration terminates.
\end{proof}

Practical aspects, such as the choice of $\kappa$ and $\eta$, are discussed in
\cref{sec:implementation}.

\section{Numerical experiments}\label{sec:implementation}

The Julia package \texttt{DynamicalPositivity}\footnote{\url{https://src.koda.cnrs.fr/alaaib/DynamicalPositivity.jl}} builds the SOS
constraints with TSSOS~\cite{TSSOS} and solves the resulting SDPs
with MOSEK~\cite{mosek}. The exact computations use rational numbers
with arbitrary-precision integers. The timings reported here were obtained on a
MacBook Pro with an Apple M2 chip and 16 GB of RAM, using Julia 1.12
and MOSEK 11.

\paragraph{Computing the box.}
We give the benchmark intervals in the original coordinates and
rescale each problem as in \cref{sec:reduction} before solving the SDPs.
The implementation uses a logarithmic norm~\cite{soderlind2006logarithmic}
to sharpen~\eqref{eq:NormBound}. For example, with
$\mu_2(A)=\lambda_{\max}((A+A^\top)/2)$, one has
\[
 \|X(t\mid X_0)\|_2\le\|X_0\|_2
 \exp\left(\int_{t_0}^{t_1}\max\{\mu_2(A(s)),0\}\,ds\right).
\]
Indeed, differentiating the squared norm gives
$\frac{d}{dt}\|X\|_2^2\le2\mu_2(A)\|X\|_2^2$. Taking the positive
part gives a single bound valid up to every stopping time.
Skew-symmetric terms cancel from $\mu_2$, and a negative logarithmic
norm contributes no growth. Rational enclosures for the entries of
the symmetric part, together with Gershgorin's theorem, give a
computable upper bound for $\mu_2(A)$ on each subinterval.

\paragraph{Precision and verification.}
We increase $r$ until the numerical lower bound is positive and round
on a decimal grid. Estimates of the smallest eigenvalues of
$\tilde S_0$ and $\tilde Z_0$ suggest a trial shift $\eta$. We check both shifted matrices
exactly and increase the shift if necessary. If the corrected bound
is too small, we refine the rounding, then increase the relaxation
order or the solver precision.

An independent checker compares the coefficients in both identities
of~\eqref{sos}, checks every Gram matrix by rational $LDL^\top$
factorization and evaluates the corrected polynomial $v_\eta$ at
$(-1,X_0)$. These checks establish the bound on the specified box.
A complete proof also requires a certified box enclosure as in
\cref{sec:reduction} and, when $q\ne1$, a check that $q\ge1$ on
the interval to justify~\eqref{eq:qgen}.

\paragraph{Sensitivity to the minimum.}
In the introductory example, replace $1/5$ by a parameter $\gamma$.
The minimum of $p_\gamma=2tx_1-x_1^2+\gamma$ along
$x(t)=\frac59(e^t-1)$ on $[0,1]$ is exactly $\gamma$. As
\cref{tab:margin} shows, the certified bound stays close to the
minimum down to $\gamma=10^{-4}$.  The loss
$3\eta N$ in \cref{prop:lift} can consume the entire margin when
$\gamma$ is small.

\begin{table}[ht]
\centering
\small
\begin{tabular}{rr}
\toprule
Minimum $\gamma$ & Certified lower bound\\
\midrule
$10^{-1}$ & $9.999\cdot10^{-2}$\\
$10^{-2}$ & $9.976\cdot10^{-3}$\\
$10^{-3}$ & $9.773\cdot10^{-4}$\\
$10^{-4}$ & $8.419\cdot10^{-5}$\\
$10^{-5}$ & $2.065\cdot10^{-6}$\\
$10^{-6}$ & $1.586\cdot10^{-7}$\\
$10^{-7}$ & ---\\
$10^{-8}$ & ---\\
\bottomrule
\end{tabular}
\caption{Lower bounds for $p_\gamma$ along the trajectory, displayed
to four significant digits. The scalar equation has order $k=1$ and
the free Gram blocks have size $N=10$. A dash means that the run did
not produce a positive certificate.}
\label{tab:margin}
\end{table}

\paragraph{Dependence on the differential order.}
At relaxation order $r$, each free Gram block has size
$N=\binom{k+1+r}{r}$. To illustrate the effect of $k$, consider
\[
 y_k(t)=e^{-t}\frac{t^{k-1}}{(k-1)!},\qquad
 \left(\frac{d}{dt}+1\right)^k y_k=0 .
\]
We certify $y_k<c$ on $[0,10]$ for $1\le k\le8$, with a target
gap of $10^{-2}$ between $c$ and the maximum. Differentiation gives
the maximum at $t=k-1$ for these orders.  \Cref{tab:order} separates search time from verification
time.

\begin{table}[ht]
\centering
\small
\begin{tabular}{rrrr}
\toprule
Order $k$ & $N$ & Computation (s) & Verification (s)\\
\midrule
1 & 3  & 0.03 & 0.07\\
2 & 10 & 0.04 & 0.07\\
3 & 15 & 0.15 & 0.04\\
4 & 21 & 0.25 & 0.16\\
5 & 28 & 0.72 & 0.27\\
6 & 36 & 1.10 & 0.63\\
7 & 45 & 2.37 & 1.02\\
8 & 55 & 5.07 & 2.21\\
\bottomrule
\end{tabular}
\caption{Times for computing and verifying certificates of $y_k<c$ on
$[0,10]$ with a target gap of $10^{-2}$. The computation includes the
SDP solves and the rational correction.}
\label{tab:order}
\end{table}

\paragraph{Examples of D-finite functions.}
\Cref{tab:examples} reports positivity certificates for functions
from~\cite{BJM17}. The timings include computation and verification
and exclude compilation. The first function has the rational initial
value $1/4$ at $0$, whereas its value at $-1$ is irrational. The negative interval can therefore be treated by reversing
time, $t=-s$, so both runs can start at zero. The logarithmic
derivative of the first function is $(t+15)/(2(t+16))$, which is positive on $[-1,1]$.
Both trigonometric functions decrease on their respective
intervals. Consequently the minima in the table are endpoint values.

\begin{table}[htbp]
\centering\small
\setlength{\tabcolsep}{5pt}
\begin{tabular}{lccrrr}
\toprule
Inequality & Interval & $\deg v$ & Lower bound & Minimum & Time (s)\\
\midrule
$e^{t/2}/\sqrt{t+16}>0$          & $[0,1]$       & 1 & 0.0618 & 0.250 & $<0.1$\\
$e^{t/2}/\sqrt{t+16}>0$          & $[-1,0]$      & 1 & 0.1328 & 0.157 & $<0.1$\\
$\frac32\cos t-\frac12\sin t>0$  & $[0,1]$       & 4 & 0.3895 & 0.390 & 0.6\\
$\cos t/(2t^2+1)>0$              & $[0,1]$       & 4 & 0.1791 & 0.180 & 0.2\\
$\cos t/(2t^2+1)>0$              & $[0,\frac75]$ & 4 & 0.0208 & 0.035 & 0.2\\
\bottomrule
\end{tabular}
\caption{Certified lower bounds and trajectory minima, shown as rounded
decimals. The certificates themselves use rational arithmetic.}
\label{tab:examples}
\end{table}

The two trigonometric examples illustrate \cref{rem:relation}.
Writing $x_1=x$ and $x_2=\dot x$, we have
$x_1^2+x_2^2=5/2$ for the linear combination of sine and cosine.
For $x=\cos t/a(t)$ with $a(t)=2t^2+1$, differentiation of
$a(t)x(t)=\cos t$ gives
\[
 (a(t)x_1)^2+(a(t)x_2+4t x_1)^2=1.
\]
Both trajectories therefore satisfy polynomial relations, yet the
relaxations yield positive certificates.

\paragraph{Singular points.}
The standard equations for Bessel and Struve functions have a
singular point at zero. Away from zero, the initial values need not be rational, but one can start with a certified
rational box $B_0$ enclosing them. In this case the initial
inequality must hold throughout $B_0$. For instance, an SOS identity
for $v(t_0,X)-\lambda$ on $B_0$ with $\lambda>0$ supplies the required
bound. The trajectory enclosure must also cover the solutions from all initial states in $B_0$. Using such enclosures, we obtained certificates for
Tur\'an-type inequalities for Struve functions~\cite{BPS17} on
$[1/2,5.7]$ and for $J_0>0$ on $[1/2,2.4]$. Extending these bounds to
zero requires a separate local argument, for example a rigorous series
enclosure~\cite{mezzarobba2016,mezzarobba2019}.

\paragraph{Extensions.}\label{par:ext}
The implementation also accepts polynomial systems $\dot X=F(t,X)$
with rational coefficients.
For an affine system $\dot X=A(t)X+b(t)$, adjoining the constant
coordinate $1$ yields a homogeneous linear system for the enclosure
calculation. For a general polynomial system, the user supplies a
certified box containing the solution on the whole interval.

For completeness, we give a direct argument for this extension.
Work on the rescaled interval $[-1,1]$ and write $\xi(t)=X(t\mid X_0)$.
Let $L$ and $H$ be uniform Lipschitz constants in $X$ for $F$ and $p$
on the box. Set
\[
 R(t,X)=e^{2L(1-t)}\|X-\xi(t)\|_2^2 .
\]
With $u=X-\xi(t)$ and $\mathcal{L}_F=\partial_t+F\cdot\nabla_X$, we have
\[
 \mathcal{L}_F R
 =2e^{2L(1-t)}\big(u^\top(F(t,X)-F(t,\xi(t)))-L\|u\|_2^2\big)\le0.
\]
For $\varepsilon>0$, define
\begin{equation}\label{eq:smooth-bound}
 v_\varepsilon(t,X)=p^\star-\varepsilon(3-t)-\frac{H^2}{4\varepsilon}R(t,X).
\end{equation}
Since $p(t,X)\ge p^\star-H\|u\|_2$ and
$H\|u\|_2\le\varepsilon+H^2\|u\|_2^2/(4\varepsilon)$, we obtain
\begin{equation}\label{eq:strict}
 p-v_\varepsilon\ge\varepsilon,\qquad
 \mathcal{L}_Fv_\varepsilon\ge\varepsilon,\qquad
 v_\varepsilon(-1,X_0)=p^\star-4\varepsilon.
\end{equation}
The same estimates apply to $F(t,X)=A(t)X$ with rational $A$ as in
\cref{sec:problem}, in which case $q\,\mathcal L_Av_\varepsilon\ge\varepsilon$.

The function $v_\varepsilon$ is at most quadratic in $X$ with $\mathcal{C}^1$ coefficients
in $t$. Approximate each time derivative uniformly by a polynomial
and integrate, matching the coefficient at $-1$. This gives a polynomial
$w$ with the same initial value. The function and its first derivatives
are approximated uniformly on the box, so we can retain a margin of
$\varepsilon/2$ in both inequalities. For polynomial $F$, take $q=1$
and $d_A=\max\{0,\max_j\deg F_j-1\}$ in \cref{sec:SDP}.
By \cref{thm:putinar}, both polynomial inequalities have SOS
representations at some common order, which we can increase so that
$\deg w\le2r-d_A$. When $p^\star>0$, choosing $\varepsilon<p^\star/4$
gives a positive initial value. The rational correction in
\cref{sec:exact} then applies unchanged.

\section{Conclusion}\label{sec:conclusion}

For a D-finite trajectory with rational data on a compact interval free
of singularities, strict positivity of $p$ is equivalent to the
existence of a rational SOS certificate with positive initial value. 
The moment--SOS hierarchy of finite-dimensional semidefinite relaxations  provide a sequence of  converging lower bounds. 
We also showed how to transform the numerical semidefinite solver output into an exact positivity certificate.  
We now outline several investigation tracks of interest. 

\paragraph{Degree in the state variables.}
The function in~\eqref{eq:smooth-bound} is at most quadratic in $X$.
As shown in \cref{par:ext}, only its coefficients in time
need to be approximated. Rounding can preserve the zero coefficients
of higher state degree, and the final correction depends only on time.
Thus one may restrict the search to $\deg_X v\le2$ without losing
completeness for strict positivity.

Degree one in $X$ can fail on a fixed box even when $p$ is affine in $x$.
Consider $\dot x=0$, $x(-1)=0$ and $p(t,x)=\frac12+tx$ on $[-1,1]^2$.
The minimum along the trajectory is $\frac12$.
Any feasible $v$ satisfies $v(-1,1)\le-\frac12$ and
$v(-1,-1)\le v(1,-1)\le-\frac12$. If $v$ is affine in $x$, averaging
gives $v(-1,0)\le-\frac12$. Yet $v=\frac14-x^2$ works, since
$\partial_t v=0$ and $p-v=(x+t/2)^2+(1-t^2)/4$.

For $p$ affine in $X$ and $\deg_X v\le2$, both $p-v$ and $q\,\mathcal{L}_Av$
have the form $z^\top H(t)z$ with $z=(1,X^\top)^\top$. Certifying
$H(t)\succeq0$ on $[-1,1]$ by matrix SOS techniques~\cite{SH06}
would use only the monomials $t^j$ and $t^jx_i$ in the Gram basis.
This condition enforces nonnegativity on the entire state space.
It would be useful to compare its cost and the resulting bounds with
those obtained by exploiting term sparsity on the box~\cite{WSKM23}.

\paragraph{Algebraic relations along the trajectory.}
For the oscillator in \cref{rem:relation}, $u=x_1^2+x_2^2-1$ satisfies
$\mathcal{L}_Au=0$. Hence $\mathcal{L}_A$ acts on the quotient by $\langle u\rangle$,
where one can eliminate all powers of $x_2$ above one. More generally,
an ideal $J$ of known trajectory relations with $q\,\mathcal{L}_A(J)\subseteq J$
allows both identities to be reduced modulo $J$. SOS optimization
on varieties~\cite{laurent2008sums,halaseh2026duality} and results on closedness of truncated
quadratic modules~\cite{marshall2008positive}
provide a starting point. The issue for exact certification is to
construct a rational partition of unity in the reduced basis and
bound the loss in the correction~\cite{HIM26}.

\paragraph{Relaxation order and precision.}
How large must $r$ be to certify a positive bound when the minimum
$\gamma=p^\star$ is small, as in \cref{tab:margin}? 
Following~\cite{STL26}, one could combine approximation bounds for
D-finite functions~\cite{BJM17} with degree bounds for SOS representations on a box~\cite{BGHKKMSVV26}. 
A second step is to bound the precision needed for the correction. 

\paragraph{Infinite time intervals.}
On $[0,\infty)$, a strictly positive function such as $e^{-t}$ may
have zero infimum. A certificate with positive initial value requires
a uniform margin. For autonomous dynamics and $p=p(X)$, one could
first certify positivity up to a time $T$, then prove that $X(T)$
belongs to the maximal positively invariant subset of a compact
region where $p\ge\delta>0$. Inner approximations of this subset
are available for polynomial systems~\cite{OTH19}. A direct
infinite-horizon approach could instead combine auxiliary
functions~\cite{fantuzzi2020bounding} with positivity results on
half-strips in the scalar case~\cite{NP12}. It would require a
replacement for the bounded-time correction $2-t$.

\section*{Acknowledgments}
This work has been supported by the AI Interdisciplinary Institute ANITI funding through the French ``France 2030'' program under the Grant agreement No.~ANR-23-IACL-0002, the European Union’s HORIZON–MSCA-2023-DN-JD programme under the Horizon Europe (HORIZON) Marie Skłodowska-Curie Actions, grant agreement 101120296 (TENORS). 
The authors acknowledge the use of AI for mathematical writing and numerical experiments.

\begingroup
\fontsize{10.5}{12.9}\selectfont
\let\standardbibliography\thebibliography
\renewcommand{\thebibliography}[1]{%
  \standardbibliography{#1}%
  \setlength{\itemsep}{2.5pt plus 1pt minus 1pt}%
  \setlength{\parsep}{0pt}%
  \setlength{\parskip}{0pt}}
\newcommand{\etalchar}[1]{$^{#1}$}

\endgroup

\clearpage
\appendix

\section{The certificate of the example}\label{app:cert}

The certificate of \cref{fig:cert} is
\[
\begin{aligned}
v={}&\tfrac{199}{1000}+\tfrac{3}{500}t+\tfrac{1}{500}x_1-\tfrac{379}{250}t^2+\tfrac{707}{125}tx_1\\
&-\tfrac{98}{25}x_1^2+\tfrac{132}{125}t^3-\tfrac{297}{125}t^2x_1-\tfrac{43}{125}tx_1^2+\tfrac{246}{125}x_1^3,
\end{aligned}
\]
with $v(0,0)=\frac{199}{1000}$. The trajectory solves $\dot x_1=x_1+\frac59$, $x_1(0)=0$, and
stays in $K=[0,1]^2$. With $b=(1,t,x_1,t^2,tx_1,x_1^2)^\top$ and $b_1=(1,t,x_1)^\top$, both identities
hold exactly,
\begin{align*}
p-v&=b^\top G_{s_0}b+t(1-t)\,b_1^\top G_{s_1}b_1+x_1(1-x_1)\,b_1^\top G_{s_2}b_1,\\
\mathcal{L}v&=b^\top G_{z_0}b+t(1-t)\,b_1^\top G_{z_1}b_1+x_1(1-x_1)\,b_1^\top G_{z_2}b_1,
\end{align*}
where $\mathcal{L}v=\partial_tv+\big(x_1+\frac59\big)\partial_{x_1}v$ and the following rational
matrices are positive semidefinite.
{\small\setlength{\arraycolsep}{4pt}
\[
G_{s_0}=\begin{pmatrix}
1/1000 & -3/1000 & -3/1000 & 3/1000 & -1/500 & 17/3000 \\
-3/1000 & 151/100 & -913/500 & -158/125 & 49/500 & 677/500 \\
-3/1000 & -913/500 & 4393/1500 & 733/500 & -227/500 & -272/125 \\
3/1000 & -158/125 & 733/500 & 184/125 & -112/125 & -94/125 \\
-1/500 & 49/500 & -227/500 & -112/125 & 416/125 & -28/25 \\
17/3000 & 677/500 & -272/125 & -94/125 & -28/25 & 296/125
\end{pmatrix},
\]
\[
G_{z_0}=\begin{pmatrix}
8/1125 & -2/225 & -43/9000 & 1/200 & 31/9000 & 1/300 \\
-2/225 & 1223/500 & -1427/9000 & -56/25 & -289/500 & 27/250 \\
-43/9000 & -1427/9000 & 1381/750 & 39/500 & 91/250 & -403/125 \\
1/200 & -56/25 & 39/500 & 4 & -256/125 & 56/125 \\
31/9000 & -289/500 & 91/250 & -256/125 & 648/125 & -52/25 \\
1/300 & 27/250 & -403/125 & 56/125 & -52/25 & 864/125
\end{pmatrix},
\]
\[
G_{s_1}=\begin{pmatrix}
0 & 0 & 0 \\
0 & 184/125 & -112/125 \\
0 & -112/125 & 98/125
\end{pmatrix},\quad
G_{s_2}=\begin{pmatrix}
1/250 & 0 & -1/125 \\
0 & 26/25 & -28/25 \\
-1/125 & -28/25 & 296/125
\end{pmatrix},
\]
\[
G_{z_1}=\begin{pmatrix}
16/125 & -6/25 & -6/125 \\
-6/25 & 4 & -256/125 \\
-6/125 & -256/125 & 432/125
\end{pmatrix},\quad
G_{z_2}=\begin{pmatrix}
164/125 & 58/125 & -68/25 \\
58/125 & 328/125 & -52/25 \\
-68/25 & -52/25 & 864/125
\end{pmatrix}.
\]
}

\end{document}